\documentclass[twoside,11pt]{article}
\usepackage{graphicx}
\usepackage[english]{babel}
\usepackage{amsmath}
\usepackage{amsthm}
\usepackage{cases}
\usepackage{amsfonts}
\usepackage{amssymb}
\usepackage{colortbl,dcolumn}
\usepackage{float}
\usepackage{tikz}
\usepackage{paralist}  

\newtheorem{lemma}{\bf Lemma}[section]
\newtheorem{theorem}{\bf Theorem}[section]
\newtheorem{proposition}{\bf Proposition}[section]

\newtheorem{remark}{\bf Remark}[section]

\numberwithin{equation}{section}

\usepackage[colorlinks=true]{hyperref}

\hypersetup{linkcolor=blue, urlcolor=blue, citecolor=blue}

\allowdisplaybreaks[3]
\begin{document}
	
	\title{{Cylindrical wave fronts for scalar viscous conservation laws in cylinder: Part II. Stability in 2-D}
		\footnotetext{\small
			$^\dagger$ Corresponding author. $^*$ Corresponding author.}
		\footnotetext{\small E-mail addresses: caiyang23@mails.jlu.edu.cn (Y. Cai), liucc@jlu.edu.cn (C. Liu), ming.mei@mcgill.ca (M. Mei). \ \ } }

	\author{{Yang Cai$^1$, Changchun Liu$^{1,\dagger}$, Ming Mei$^{2,3,4,*}$}\\[2mm]
	\small\it $^1$School of Mathematics, Jilin University,
	Changchun, 130012, China \\
	\small\it $^2$School of Mathematics and Statistics, and Jiangxi Center of Applied Mathematics,\\
	\small \it  Jiangxi Normal University, Nanchang, Jiangxi, 330022, China \\
	\small\it $^3$Department of Mathematics, Champlain College Saint-Lambert,\\
	\small\it     Saint-Lambert, Quebec, J4P 3P2, Canada\\
	\small\it $^4$Department of Mathematics and Statistics, McGill University,\\
	\small\it     Montreal, Quebec, H3A 2K6, Canada  }

\date{}

\maketitle

\begin{abstract}
	We study the nonlinear stability and convergence rates to
	cylindrical traveling fronts $U(x_1+c_*t,y)$  involving $y$ in the cross section  for the scalar viscous conservation law in a two-dimensional
	Neumann cylinder $\Sigma=\mathbb R\times(d_1,\bar d_1)$:
	\[
	u_t-\Delta u+\bigl(f(u)+\alpha(y)\bigr)u_{x_1}=0, \  (x_1,y)\in\Sigma, \ t>0,
	\]
	where $c_*$ is the wave speed. This paper develops the classic result on stability of planar traveling waves $U(x_1+ct)$ (free for $y$) in a cylinder studied by Kenig and Merle [{\it Commun. Pure Appl. Math.}, 59 (6) (2006), 769--796]. A key challenge arises from the genuine cylindrical front $U(x_1+c_*t,y)$ involving the cylinder $\Sigma=\mathbb R\times(d_1,\bar d_1)$, which makes the setting for perturbed equation and the energy estimates totally different and nontrivial. The approach of proof is based on the elementary $L^2$-energy estimates. However,  to derive algebraic convergence rates, we technically introduce a
	fixed transverse correction function and a weight function to delete the gaps for the perturbations around the cylindrical waves in a suitable weighted space.  This work can be reviewed as  the first framework for the stability of genuine cylindrical wave fronts for viscous conservation laws.


\indent \textbf{AMS (2020) Subject Classification}: 35B40, 35K55, 35B35
\end{abstract}

\tableofcontents

\baselineskip=15pt

\section{Introduction}\label{section 1}
\subsection{Modeling equations}
\begin{figure}[htbp]
\centering
\includegraphics[width=.76\textwidth]{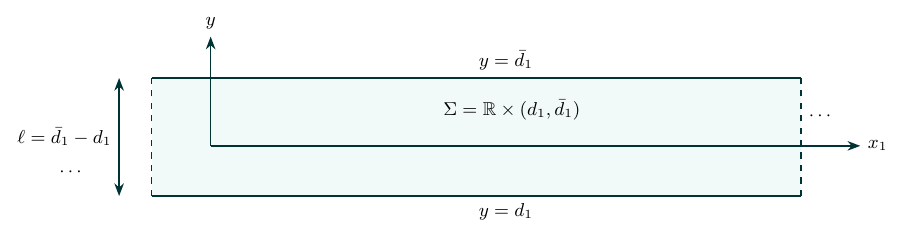}
\caption{The two-dimensional infinite strip.
The dashed segments indicate truncation of the drawing.}
\label{figure 1}
\end{figure}

In this paper, we consider the stability of the cylindrical wave front solution of the following scalar viscous conservation law in a 2D infinite cylinder
\begin{align}
	\label{1-1}
	&\partial_tu-\Delta u+\bigl(f(u)+\alpha(y)\bigr)u_{x_1}=0,\quad x\in\Sigma,\ t>0,
	\\
	\label{1-2}
	&u_{\nu}=0,\quad\text{on }\partial\Sigma,
	\\
	\label{1-3}
	&u(0,x)=u_0(x),\quad x\in\Sigma,
\end{align}
where $x=(x_1,y)\in\Sigma=\mathbb R\times\omega$,
$\omega=(d_1,\bar d_1)$, and the end states are $u_-=0$ and $u_+=1$.
Here $x_1$ is the axial coordinate, $y$ is the transverse coordinate,
and $\nu$ denotes the outward normal on the lateral boundary.
The two-dimensional cylinder is the infinite strip shown in
Figure~\ref{figure 1}.

The coefficient $\alpha(y)$ represents axial transport by a background
flow whose velocity varies across the strip. Such transport can be
generated by moving walls: viscous stresses transmit their axial motion
to the fluid. If the walls at $d_1$ and $\bar d_1$ move at velocities
$V_0$ and $V_1$, the fully developed Couette profile is
\[
\alpha(y)=V_0+(V_1-V_0)\frac{y-d_1}{\bar d_1-d_1};
\]
see \cite[Section~2.2.2]{TongFluids}.
Because $\alpha$ depends only on $y$, its advection term has the
conservative form $\alpha(y)u_{x_1}=\partial_{x_1}(\alpha(y)u)$.
Together with $f(u)u_{x_1}=\partial_{x_1}H(u)$, $H'=f$, this gives
the axial flux $H(u)+\alpha(y)u$. The shear has no component normal
to the strip walls, so the Neumann condition makes the total boundary
flux vanish.
We assume $\alpha\in C^3(\bar\omega)$ and require the initial compatibility
condition $(u_0)_\nu=0$ on $\partial\Sigma$.

For flux function,  without loss of generality, we assume
\begin{align}
	\label{1-4}
	f\in C^4(\mathbb{R})\text{ and }f'(s)<0\quad(0\le s\le1).
\end{align}
Assumption \eqref{1-4} will be used in the stability analysis.

\begin{remark}\label{remark 1.1}
In the classical setting for viscous shocks of scalar conservation laws, one often considers $u_->u_+$ together with a convex flux $H$, so that $f=H'$ satisfies $f'>0$. In the present paper, the end states are ordered oppositely, namely $u_-=0<u_+=1$. Accordingly, we assume $f'<0$, which is consistent with the increasing traveling front considered here.
\end{remark}

For convenience, we define
\[
H(u):=\int_0^u f(v)\,dv.
\]

When the spatial dimension $n=1$, the equation reduces, up to a constant axial drift, to the following scalar viscous conservation law:
\begin{equation}
	\label{1-5}
	\begin{cases}
		\partial_tu-u_{xx}+H(u)_{x}=0,\quad x\in\mathbb{R}, t>0,
		\\
		u(0,x)=u_0(x), \quad x\in\mathbb{R};~u_0(-\infty)=u_-,~u_0(+\infty)=u_+,
	\end{cases}
\end{equation}
which admits a traveling front solution $U(\xi)$, where $\xi=x+ct$, satisfying
\[
U(\xi)\to u_\pm,\qquad\text{as }\xi\to\pm\infty,
\]
under the Rankine-Hugoniot condition:
\[
c=-\frac{H(u_+)-H(u_-)}{u_+-u_-}
\]
and the generalized shock condition:
\[
\operatorname{sign}\left(c(U-u_\pm)+H(U)-H(u_\pm)\right)
=\operatorname{sign}(u_+-u_-),
\quad\text{for }\min(u_-,u_+)<U<\max(u_-,u_+).
\]

\subsection{Cylindrical traveling waves}
Let us recall cylindrical traveling waves whose existence and regularity have been studied in the first part of this series of studies \cite{CaiLiuMeiPartI}.

\begin{figure}[htbp]
\centering
\includegraphics[width=.78\textwidth]{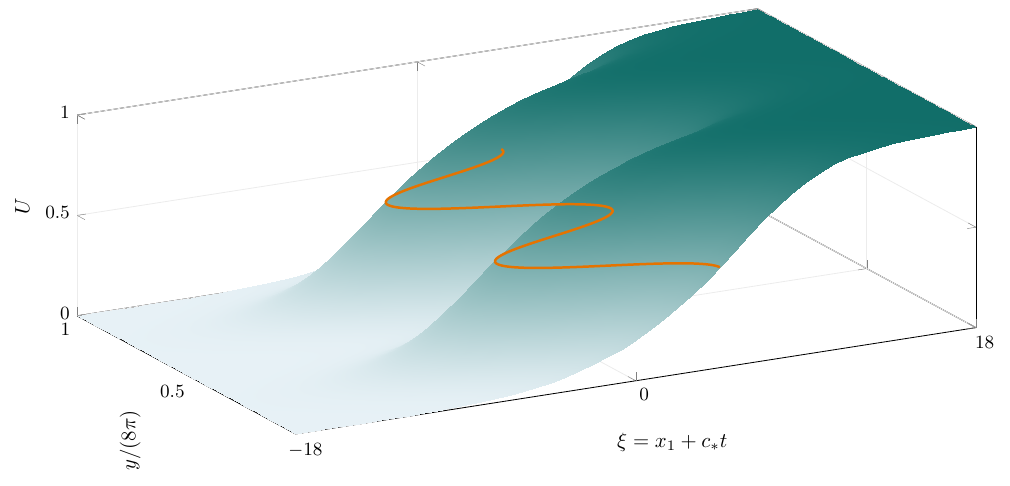}
\caption{Numerical increasing front for $f(u)=1-2u$ and
$\alpha(y)=1+\cos(y/2)$ on $\omega=(0,8\pi)$, with end states $0$ and $1$.
Here $c_*=-1$ and $\xi=x_1+c_*t$; the highlighted curve is $U=1/2$.}
\label{figure 2}
\end{figure}

A cylindrical traveling front is a solution of the form
$u(t,x_1,y)=U(\xi,y)$, where $\xi=x_1+c_*t$, whose profile
connects the constant states $0$ and $1$ and satisfies
\begin{equation}\label{1-6}
 \begin{cases}
 -\Delta U+\bigl(f(U)+\alpha(y)+c_*\bigr)U_\xi=0,
 \quad\text{in }\Sigma,\\
 U_y=0,\quad\text{on }\partial\Sigma,\\
 U(-\infty,y)=0,\quad U(+\infty,y)=1.
 \end{cases}
\end{equation}
The end-state limits are uniform in $y\in\bar\omega$.
In Part I, we established existence, strict axial monotonicity and
uniqueness up to axial translation in \cite[Theorem~1.1]{CaiLiuMeiPartI},
exponential decay in \cite[Theorems~2.1--2.2]{CaiLiuMeiPartI}, and
precise endpoint expansions in \cite[Theorems~3.1--3.2]{CaiLiuMeiPartI}.
The speed is determined by
\begin{equation}\label{1-7}
 c_*=-\int_0^1 f(s)\,ds-\bar\alpha,
 \qquad \bar\alpha=\frac1{|\omega|}\int_\omega\alpha(y)\,dy.
\end{equation}
In particular, $0<U<1$ and $U_\xi>0$.
When $\alpha$ is constant, the profile is independent of $y$
and reduces to a planar front.
For nonconstant $\alpha(y)$, the profile depends nontrivially
on the transverse variable.
Figure~\ref{figure 2} displays a numerical front for an oscillatory
shear coefficient, illustrating the transverse structure of the wave considered here.

\subsection{Background of study}
The present paper is concerned with the nonlinear stability of these
cylindrical fronts and the convergence rates of the original 2-D solution to the cylindrical traveling wave. Here we are going to have a short review on the progress of stability of viscous shock waves for Burgers equations.

For spatial dimension $n=1$, the study of the stability of traveling front solutions to \eqref{1-5} was initiated by Il'in and Ole\u{\i}nik in \cite{Il'in1958} and \cite{Il'in1960}, where the maximum principle played a crucial role in the proof of stability. Based on semigroup analysis of the linearized operator, Sattinger \cite{Sattinger1976} analyzed the spectral structure of the operator associated with the linearized equation and estimated its resolvent in a given weighted space. By the implicit function theorem, Sattinger \cite{Sattinger1976} further established that the solution converges asymptotically to the traveling front solution $U$ as $t\to+\infty$ with an exponential decay rate.

In a new weighted space, Jones, Gardner and Kapitula \cite{Jones1993} obtained the stability of the traveling front solution $U(x+ct)$ based on the anti-derivative technique, Duhamel's formula, and a novel resolvent estimation technique, with an algebraic decay rate depending on the exponent of the weight function.

Energy methods also constitute a major approach in the study of the stability of traveling front solutions. Matsumura and Nishihara \cite{MatsumuraNishihara1985} established the asymptotic stability of traveling wave solutions for a one-dimensional model system associated with compressible viscous gas by an anti-derivative formulation and $L^2$ energy estimates, and, independently, Goodman \cite{Goodman1986} established the nonlinear asymptotic stability of weak viscous shock profiles for systems of conservation laws by a related anti-derivative and energy method. Kawashima and Matsumura \cite{Kawashima1985} studied, among other problems in one-dimensional gas dynamics, the stability and decay of scalar viscous shock profiles by means of the anti-derivative technique and energy estimates. Matsumura and Nishihara \cite{Matsumura1994} treated scalar viscous conservation laws with non-convex nonlinearity by the weighted energy method. Kawashima and Matsumura \cite{Kawashima1994} studied the stability of shock profiles in viscoelasticity with non-convex constitutive relations; see also the first stability result on degenerate shocks for the non-convex flux conservation laws  investigated by Mei \cite{Mei1995}, the $L^1$-stability by Freist\"uhler-Serre \cite{Freistuhler1998} by the semi-group method, the stability for degenerate diffusion case by Osher-Ralston \cite{Osher1982},  the stability with periodic perturbations by Xin-Yuan-Yuan \cite{Xin-Yuan-Yuan}, and the other classic results by T.-P. Liu \cite{Liu1985}, Szepessy-Xin \cite{Szepessy1993}, Weinberger \cite{Weinberger1990},  and the references therein.

Recently, Kang--Vasseur--Wang \cite{Kang1} and Kang-Vasseur-Wang \cite{Kang2} introduced the relative entropy method and $a$-contraction method to show the $L^2$-stability of waves, which
significantly improve and develop the existing stability results by the anti-derivative method.  For the viscous conservation law with cubic flux $H(u)=u^3$, the Riemann structure shows that there is superposition of shock wave and rarefaction wave, the stability of the superposition was shown by Huang--Wang--Zhang \cite{Huang-Wang-Zhang}. When the viscosity is with unbounded singularity, the stability of viscous shock waves was obtained by Mei and his collaborators in \cite{Li-2026, Li-2025, Xu-Mei-Nave-Sheng} by singular-weighted energy method.

For $n\ge2$,  in the full space $\mathbb{R}^n$, Goodman \cite{Goodman1989} investigated the stability of the planar traveling front $U(x_1+ct)$ for the following scalar viscous conservation law in $\mathbb{R}^2$
\begin{align}
	\label{1-8}
	u_t-\Delta u+F_1(u)_{x_1}+F_2(u)_y=0,
\end{align}
 by the energy method, under the condition that $u_--u_+$ is sufficiently small and the initial perturbation belongs to a weighted space.
Here $F_1$ is a strictly convex axial flux, and $F_2$ is the transverse flux. Goodman \cite{Goodman1989} introduced a transverse shift $\delta(t,y)$ to enforce zero axial mass of the residual perturbation. In the special case of $F_2=0$, the shift satisfies the heat equation $\delta_t=\delta_{yy}$. For a general transverse flux, Goodman  \cite{Goodman1989} obtained the stability
\[
u\to U(x_1+ct-\delta(t,y)), \ \ t\to+\infty.
\]

Subsequently, Nishikawa \cite{Nishikawa1998} investigated the stability of the planar traveling front $U(x_1+ct)$ for equation \eqref{1-8} with $F_2(u)=0$. By using the time-weighted energy method, Nishikawa established algebraic decay estimates, where the decay rate depends on the weight function associated with the initial perturbation and on the weighted space of the initial shift $\delta(0,y)$.

On the other hand, in the cylindrical domain $\widetilde\Sigma=\mathbb{R}\times\widetilde\omega\subset\mathbb{R}^n$ with $n\ge2$, Kenig and Merle \cite{Kenig2006} investigated the asymptotic stability of a planar traveling wave $U(x_1+ct)$ for the scalar viscous conservation law
\begin{equation}
	\begin{cases}
		\label{1-9}
		\partial_tu-\Delta u+H(u)_{x_1}=0,
		\quad x\in\widetilde\Sigma,\ t>0,
		\\
		u_{\nu}=0,
		\quad\text{on } \partial\widetilde\Sigma,
		\\
		u(0,x)=u_0(x),
		\quad x\in\widetilde\Sigma.
	\end{cases}
\end{equation}
When $\|u_0-U\|_{L^1(\widetilde\Sigma)}\le A$,  they \cite{Kenig2006} used the Liouville theorem to prove uniform $L^\infty$ convergence to the orbit of spatial translates of $U(x_1+ct)$ in the form of
\[
\inf_{\widehat{x}_1\in\mathbb R}
\left\|u(t,\cdot)-U(\cdot+\widehat{x}_1+ct)\right\|_{L^\infty(\widetilde\Sigma)}
\le g_A(t) \to 0, \mbox{ as } t\to\infty,
\]
 but no convergence rate was derived for $g_A(t)$.
Furthermore, by selecting the shift constant $x_0$ as
\[
\int_{\widetilde\Sigma}\bigl(u_0(x)-U(x_1+x_0)\bigr)\,dx=0,
\]
 they \cite{Kenig2006} showed the stability of planar traveling wave in both $L^1$- and $L^\infty$-sense.

However, the stability for the genuine cylindrical traveling waves $U(x_1+c_*t,y)$ is open due to the special structure of the cylindrical wave which involves $y$ in the cross-section $\omega=(d_1,\bar d_1)$. The existence of such cylindrical traveling  waves was recently proved in the first part of this series of study \cite{CaiLiuMeiPartI} by proposing a new technique for
topological method to Fredholm operators on the infinite cylinder. Here,
to prove the stability of such cylindrical traveling fronts is the main target of the present paper. The technical issues will be stated in Remark \ref{remark 1.2} later.

To our knowledge, this is the first nonlinear asymptotic
stability result for transversely dependent cylindrical wave
fronts of scalar viscous conservation laws.
The planar wave profiles considered by Kenig and Merle
\cite{Kenig2006} can be regarded as a special case of the cylindrical fronts
studied here, obtained when $\alpha$ is constant.

\subsection{Stability of cylindrical traveling fronts}

Before stating our main stability theorems, let us give the following notations.

Throughout the paper, $L^p(\Sigma)$ ($1 \leq p \leq +\infty$) denotes the standard Lebesgue space on $\Sigma$ endowed with the norm
\[
\|f\|_{L^p}
=\|f\|_{L^p(\Sigma)}
=
\begin{cases}
	\displaystyle \left( \int_{\Sigma} |f(x)|^p \, dx \right)^{1/p}, & 1 \le p < +\infty, \\[1ex]
	\displaystyle \underset{x \in \Sigma}{\mathrm{ess\,sup}}\, |f(x)|, & p = +\infty.
\end{cases}
\]
For any integer $k\ge0$ and $1\le p<+\infty$, $W^{k,p}(\Sigma)$ denotes the Sobolev space of order $k$ equipped with the norm
\[
\|h\|_{W^{k,p}(\Sigma)}
=\left(\sum_{|\kappa|\le k}\|D^\kappa h\|_{L^p(\Sigma)}^p\right)^{1/p},
\]
where $\kappa=(\kappa_1,\kappa_2)\in\mathbb N^2$ and
$D^\kappa=\partial_{x_1}^{\kappa_1}\partial_y^{\kappa_2}$.
In particular, when $p=2$, we write $H^k(\Sigma)=W^{k,2}(\Sigma)$ with $\|h\|_{H^k}=\|h\|_{W^{k,2}(\Sigma)}$.
We also denote
\[\langle\xi\rangle=(1+\xi^2)^{1/2}.
\]
For any positive measurable weight $W$ on $\Sigma$ and any real $\gamma$, we define
\[
|v|_{\gamma,W}
:=\left(\int_\Sigma [W(x)]^\gamma|v(x)|^2\,dx\right)^{1/2},
\]
whenever the integral is finite.
Finally, $C$ and $\mu$ denote generic positive constants, whose values may vary from line to line.

We now state the main results for the initial-boundary
value problem \eqref{1-1}--\eqref{1-3}.
Let $U(x_1+c_*t,y)$ be a given cylindrical traveling wave satisfying \eqref{1-6} with speed $c_*$ determined in \eqref{1-7}, and let $\delta(t,y)$ denote the solution of the Neumann heat
equation on $\omega$ with initial value $\delta_0$:
\begin{equation}\label{2-4}
	\begin{cases}
		\delta_t=\delta_{yy},\quad\text{in }\omega,\\
		\delta_y=0,\quad\text{on }\partial\omega,\\
		\delta(0,y)=\delta_0(y),
	\end{cases}
\end{equation}
where $\delta_0(y)$ is defined by
\begin{equation} \label{delta-0}
	\delta_0(y):=\int_{\mathbb R}
	\bigl(u_0(x_1,y)-U(x_1,y)\bigr)\,dx_1.
\end{equation}
We also define
\begin{align}
 \psi_0(\xi,y)&:=\int_{-\infty}^{\xi}
 \bigl(u_0(s,y)-U(s+\delta_0(y),y)\bigr)\,ds, \label{1-10}\\
 \delta_\infty&:=\frac1{|\omega|}\int_\omega\delta_0(y)\,dy. \label{1-10-1}
\end{align}
The axial integrals defining the perturbation variables are
understood as convergent improper integrals.
Set
\begin{equation}\label{I_0}
 I_0:=\|\delta_0\|_{H^2(\omega)}
      +\|\psi_0\|_{H^2(\Sigma)}
      +\|\psi_{0\xi}\|_{H^2(\Sigma)}.
\end{equation}

Our stability results are stated as follows.

\begin{theorem}[Stability]\label{theorem 1.1}
Assume \eqref{1-4} holds and $\alpha\in C^3(\bar\omega)$.
Suppose $\delta_0\in H^2(\omega)$,
$\psi_0,\psi_{0\xi}\in H^2(\Sigma)$, and
\[
 \delta_{0y}=(\psi_0)_y=(\psi_{0\xi})_y=0
 \quad\text{on }\partial\omega.
\]
There exists $\varepsilon_0>0$ such that, if the initial perturbation size $I_0$ defined in \eqref{I_0} satisfies  $I_0\le\varepsilon_0$,
then the problem \eqref{1-1}--\eqref{1-3} admits a unique global solution
$u$ satisfying
\[
 u(t,x_1,y)-U(x_1+c_*t+\delta(t,y),y)
 \in C^0([0,+\infty);H^2(\Sigma))
 \cap L^2(0,+\infty;H^3(\Sigma)),
\]
and the time-asymptotic stability
\[
 \|u(t,x_1,y)-U(x_1+c_*t+\delta_\infty,y)\|_{L^\infty(\Sigma)}
 \longrightarrow0\qquad(t\to+\infty).
\]
\end{theorem}

\begin{theorem}[Convergence rates]\label{theorem 1.2}
Let $\gamma>0$. Assume the regularity and compatibility
conditions of Theorem~\ref{theorem 1.1}, and suppose
\[
 \int_\Sigma\langle\xi\rangle^\gamma
 |\psi_0(\xi,y)|^2\,d\xi\,dy<\infty.
\]
For $I_0$ sufficiently small, the convergence rate of the global solution $u(t,x_1,y)$ to the shifted  cylindrical wave front $U(x_1+c_*t+\delta_\infty,y)$ holds as follows
\[
 \|u(t,x_1,y)-U(x_1+c_*t+\delta_\infty,y)\|_{L^\infty(\Sigma)}
 \le C_\gamma(1+t)^{-\gamma/2},\qquad t\ge0.
\]
\end{theorem}



\begin{remark}\label{remark 1.2}
A key new ingredient in the decay analysis is the weighted
coercivity estimate in Lemma~\ref{lemma 4.1} later.
It is obtained by incorporating a fixed transverse correction
$\chi(y)$ into the spatial weight, compensating for the
transverse variation of $\alpha(y)$ and providing the weighted
dissipation needed for the algebraic decay estimates.
\end{remark}

The rest of this paper is organized as follows.
Section~\ref{section 2} introduces the
shifted perturbation problem and reduces
Theorem~\ref{theorem 1.1} to the a priori estimates established
in Section~\ref{section 3}.
Section~\ref{section 4} develops the weighted
estimates and proves Theorem~\ref{theorem 1.2}.

\section{Stability Theorem and Reformulation of the Problem}\label{section 2}
Let $U(x_1+c_*t,y)$ be the cylindrical front introduced in
Section~\ref{section 1}, satisfying \eqref{1-6}
with speed \eqref{1-7}.
We first record the profile estimates needed below.
The exponential decay of the cylindrical traveling waves was established in
\cite[Theorems~2.1--2.2]{CaiLiuMeiPartI} as follows:
\begin{align}
	\label{2-1}
	U+|\nabla U|&\le Ce^{a\xi}\quad(\xi\le0),
\qquad 1-U+|\nabla U|\le Ce^{-a\xi}\quad(\xi\ge0),
\end{align}
for some positive constants $C,a>0$.
Under \eqref{1-4} and the assumption $\alpha\in C^3(\bar\omega)$,
local elliptic estimates on translated slabs, up to the lateral boundary,
together with \eqref{2-1}, further give
\begin{align}
	\label{2-2}
	\sup_{\bar\Sigma}|D^\kappa U|&\le C_\kappa,
\qquad |D^\kappa U(\xi,y)|\le Ce^{-a|\xi|},
\quad 1\le |\kappa|\le3,
\end{align}
where $C_\kappa>0$ is a constant.
The precise $C^1$ expansions at both ends in
\cite[Theorems~3.1--3.2]{CaiLiuMeiPartI}, with their positive
principal modes and uniform remainders, imply
\begin{align}
	\label{2-3}
	M_U&:=\sup_{y\in\bar\omega}\int_{\mathbb R}\frac{|U_y(\xi,y)|^2}{U_\xi(\xi,y)}\,d\xi<+\infty.
\end{align}
Indeed, on either end $U_y$ has the same exponential order as the leading profile mode while $U_\xi$ has a strictly positive leading coefficient; on compact slabs use $U_\xi>0$.

Note that the axial integral
\[
 \int_{\mathbb R}
 \bigl(u_0(x_1,y)-U(x_1,y)\bigr)\,dx_1
\]
is generally nonzero.
Inspired by \cite{Goodman1989}, we introduce a transverse
shift $\delta(t,y)$ and investigate the stability associated
with $U(\xi+\delta(t,y),y)$.
Recall that the shift $\delta$ solves \eqref{2-4}, namely,
\[
\begin{cases}
\delta_t=\delta_{yy},\quad\text{in }\omega,\\
\delta_y=0,\quad\text{on }\partial\omega,\\
\delta(0,y)=\delta_0(y).
\end{cases}
\]
Here $\delta_0$ defined in \eqref{delta-0} has the regularity and compatibility
specified in Theorem~\ref{theorem 1.1}.

To explain the choice of $\delta$, let us consider the unshifted perturbation
$u(t,x_1,y)-U(x_1+c_*t,y)=u(t,\xi-c_*t,y)-U(\xi,y)$ in the moving coordinate $\xi=x_1+c_*t$. Its axial integral is
\[
m(t,y)=\int_{\mathbb R}\bigl[u(t,\xi-c_*t,y)-U(\xi,y)\bigr]\,d\xi.
\]
Subtracting the profile equation \eqref{1-6} from \eqref{1-1}
in the moving coordinate and formally integrating the resulting
unshifted perturbation equation over $\xi$ gives $m_t=m_{yy}$,
since the axial flux terms vanish at infinity. The lateral Neumann
conditions give $m_y=0$ on $\partial\omega$, and $m(0,y)=\delta_0(y)$.
Thus $m$ formally satisfies the same initial-boundary value problem as
$\delta$ in \eqref{2-4}.

Since $U(-\infty,y)=0$ and $U(+\infty,y)=1$, we have
\[
\int_{\mathbb R}\bigl[U(\xi+\delta,y)-U(\xi,y)\bigr]\,d\xi=\delta.
\]
Hence the axial integral of the shifted perturbation is $m-\delta$. By
uniqueness for the Neumann heat equation, the formal calculation above gives
$m=\delta$, so the axial integral vanishes. This motivates the antiderivative
formulation below.
\begin{remark}\label{remark 2.1}
The initial regularity assumptions in Theorem~\ref{theorem 1.1},
together with the exponential decay of the profile and its derivatives
in \eqref{2-1}--\eqref{2-2}, justify differentiation under the axial
integral in \eqref{delta-0}. The Neumann boundary conditions on
$u_0$ and $U$ then yield $\delta_{0y}=0$ on $\partial\omega$.
\end{remark}
Put
\[
z=\xi+\delta(t,y),\qquad S(t,\xi,y)=U(z,y),\qquad
u(t,x_1,y)=S(t,\xi,y)+\psi_\xi(t,\xi,y).
\]
Here $U_y(z,y)$ denotes differentiation with respect to the second argument while the first argument is held fixed. In particular, we have
\[
S_y=U_y(z,y)+U_\xi(z,y)\delta_y.
\]
Combining \eqref{1-1}, \eqref{1-6} and \eqref{2-4}, we obtain
\begin{align}
	\label{2-5}
	&\psi_{\xi t}-\Delta\psi_\xi
+\partial_\xi\left[H(S+\psi_\xi)-H(S)+(\alpha(y)+c_*)\psi_\xi\right] \notag\\
	&\hspace{33mm}-2U_{\xi y}(z,y)\delta_y-U_{\xi\xi}(z,y)\delta_y^2=0.
\end{align}
Thus, integrating with respect to $\xi$, we obtain
\begin{equation}\label{2-6}
\begin{cases}
\psi_t-\Delta\psi+\bigl(f(S)+\alpha(y)+c_*\bigr)\psi_\xi=G+F,\quad\text{in }(0,T)\times\Sigma,\\
\psi_y=0,\quad\text{on }(0,T)\times\partial\Sigma,\\
\psi(0,\xi,y)=\psi_0(\xi,y),
\end{cases}
\end{equation}
where $\psi_0$ is defined in \eqref{1-10} and
\begin{align}
	\label{2-7}
	G&=-\bigl[H(S+\psi_\xi)-H(S)-f(S)\psi_\xi\bigr], \notag\\
	F&=2U_y(z,y)\delta_y+U_\xi(z,y)\delta_y^2.
\end{align}
Throughout the estimates below we set
\begin{align}
	\label{2-8}
	b(t,\xi,y)&:=f(S(t,\xi,y))+\alpha(y)+c_*.
\end{align}
Since $0<S<1$, $f\in C^4(\mathbb R)$ and
$\alpha\in C^3(\bar\omega)$, we have $\|b\|_\infty\le C$.

We define the solution space of \eqref{2-6} by
\[
X(0,T)=\{\psi\in C^0([0,T];H^2(\Sigma));\quad
\psi_\xi\in C^0([0,T];H^2(\Sigma))\cap L^2(0,T;H^3(\Sigma))\}.
\]
We first state the stability result.

\begin{lemma}\label{lemma 2.1}
Assume that $\delta_0\in H^2(\omega)$ and $\delta_{0y}=0$ on $\partial\omega$.
With $\delta_\infty$ defined in \eqref{1-10-1}, set
\[
 \lambda_N=\frac{\pi^2}{(\bar d_1-d_1)^2}.
\]
Then the problem \eqref{2-4} has a unique solution $\delta\in C^0([0,+\infty);H^2(\omega))$, with
\begin{align}\label{2-9}
&\|\delta(t)-\delta_\infty\|_{H^2(\omega)}^2
\le Ce^{-2\lambda_Nt}\|\delta_0\|_{H^2(\omega)}^2,
\\
\label{2-10}
&\|\delta(t)\|_{H^2(\omega)}\le C\|\delta_0\|_{H^2(\omega)}.
\end{align}
\end{lemma}
\begin{proof}
Set $\ell=\bar d_1-d_1$. By the eigenfunction expansion for the Neumann Laplacian, we have
\[
\delta(t,y)=\delta_\infty+\sum_{k=1}^{+\infty} a_ke^{-\lambda_kt}
\cos\frac{k\pi(y-d_1)}{\ell},\qquad \lambda_k=\left(\frac{k\pi}{\ell}\right)^2.
\]
By the definition \eqref{1-10-1} of $\delta_\infty$
and H\"older's inequality, we have
\[
|\delta_\infty|\le |\omega|^{-1/2}\|\delta_0\|_{L^2(\omega)}
\le C\|\delta_0\|_{H^2(\omega)}.
\]
In addition, by the orthogonality of $\delta_0-\delta_\infty$ to constants,
$\|\delta_0-\delta_\infty\|_{H^2(\omega)}\le
\|\delta_0\|_{H^2(\omega)}$.
Since $\lambda_k\ge\lambda_N$ for $k\ge1$, the Neumann eigenfunction expansion yields
\[
\begin{aligned}
\|\delta(t)-\delta_\infty\|_{H^2(\omega)}^2
&\le C\sum_{k=1}^{+\infty}(1+\lambda_k)^2|a_k|^2e^{-2\lambda_kt}\\
&\le Ce^{-2\lambda_Nt}\sum_{k=1}^{+\infty}(1+\lambda_k)^2|a_k|^2\\
&\le Ce^{-2\lambda_Nt}\|\delta_0-\delta_\infty\|_{H^2(\omega)}^2
\le Ce^{-2\lambda_Nt}\|\delta_0\|_{H^2(\omega)}^2.
\end{aligned}
\]
This proves \eqref{2-9}. Combining \eqref{2-9} with the preceding estimate for $\delta_\infty$, we obtain \eqref{2-10}.
\end{proof}
\begin{remark}\label{remark 2.2}
By \eqref{2-9} and the one-dimensional Sobolev embedding, we have
\begin{align}
	\label{2-11}
	\|\delta_y(t)\|_{L^\infty(\omega)}+\|\delta_{yy}(t)\|_{L^2(\omega)}
&\le Ce^{-\lambda_Nt}\|\delta_0\|_{H^2(\omega)}.
\end{align}
Moreover, $\|\delta(t)-\delta_\infty\|_{L^\infty(\omega)}\le Ce^{-\lambda_Nt}\|\delta_0\|_{H^2(\omega)}$.
\end{remark}

\begin{proposition}[Local existence]\label{proposition 2.1}
	Suppose $\delta_0\in H^2(\omega)$, $\psi_0,\psi_{0\xi}\in H^2(\Sigma)$ and
	\[
	\delta_{0y}=0,\qquad (\psi_0)_y=0,\qquad (\psi_{0\xi})_y=0,
	\quad\text{on }\partial\omega.
	\] For every sufficiently small $I_0>0$, there exists $T_0>0$ such that the problem \eqref{2-6} admits a unique solution $\psi\in X(0,T_0)$ satisfying
	\[
	\sup_{0\le t\le T_0}\bigl(\|\psi(t)\|_{H^2}+\|\psi_\xi(t)\|_{H^2}\bigr)\le 2I_0.
	\]
\end{proposition}

\begin{proposition}[{\it A priori} estimates]\label{proposition 2.2}
Let $\delta_0\in H^2(\omega)$ and let $\psi$ be a solution of \eqref{2-6} in $X(0,T)$ for some $T>0$. There exists $\varepsilon_1>0$ such that, if
\[
\sup_{0\le t\le T}\bigl(\|\psi(t)\|_{H^2}+\|\psi_\xi(t)\|_{H^2}\bigr)
\le\varepsilon_1,
\qquad \|\delta_0\|_{H^2(\omega)}\le\varepsilon_1,
\]
then it holds that
\begin{align}
	\label{2-12}
	\|\psi(t)\|_{H^2}^2+\|\psi_\xi(t)\|_{H^2}^2
+\int_0^t\|\psi_\xi(s)\|_{H^3}^2\,ds
&\le C I_0^2.
\end{align}
\end{proposition}

\begingroup
\emergencystretch=1em
Proposition~\ref{proposition 2.1} is a consequence of the standard local theory for semilinear Neumann parabolic equations, so we omit the proof. Our main task in the next section is to prove Proposition~\ref{proposition 2.2}. Once it is proved,
by Propositions \ref{proposition 2.1} and \ref{proposition 2.2}, together with the usual continuation argument, we immediately obtain the following theorem.
\par
\endgroup

\begin{theorem}\label{theorem 2.1}
Assume \eqref{1-4} holds. Suppose $\delta_0\in H^2(\omega)$, $\psi_0,\psi_{0\xi}\in H^2(\Sigma)$ and $\delta_{0y}=(\psi_0)_y=(\psi_{0\xi})_y=0$ on $\partial\omega$. Then there exists $\bar\varepsilon>0$ such that, if $I_0\le\bar\varepsilon$, the problem \eqref{2-6} has a unique global solution $\psi\in X(0,+\infty)$ satisfying
\begin{align}
&\|\psi(t)\|_{H^2}^2+\|\psi_\xi(t)\|_{H^2}^2
+\int_0^t\|\psi_\xi(s)\|_{H^3}^2\,ds\le CI_0^2,
\qquad t\ge0, \label{2-13} \\
&\|\psi_\xi(t)\|_{L^\infty}\to0, \qquad t\to+\infty.
\end{align}
\end{theorem}

By \eqref{2-13}, $\psi_\xi\in L^2(0,+\infty;H^2(\Sigma))$.
Using the equation \eqref{3-19} for $v=\psi_\xi$, the coefficient
bounds \eqref{3-21}, the estimates \eqref{3-4} and \eqref{3-23},
and the global bound \eqref{2-13}, we obtain
$\psi_{\xi t}\in L^2(0,+\infty;L^2(\Sigma))$.
$\|\psi_\xi(t)\|_2^2\in W^{1,1}(0,+\infty)\cap L^1(0,+\infty)$ and thus $\|\psi_\xi(t)\|_2\to0$. Combined with the uniform $H^2$ bound and the Gagliardo--Nirenberg inequality, this gives $\|\psi_\xi(t)\|_{L^\infty}\to0$ as $t\to+\infty$.

\begin{proof}[Proof of Theorem~\ref{theorem 1.1}]
Let $\psi$ be the global solution given by Theorem~\ref{theorem 2.1}
and let $\delta$ solve \eqref{2-4}. Define
\[
 u(t,x_1,y)=U(\xi+\delta(t,y),y)+\psi_\xi(t,\xi,y),
 \qquad \xi=x_1+c_*t.
\]
The perturbation formulation \eqref{2-5}--\eqref{2-7} gives a solution of
\eqref{1-1}--\eqref{1-3}, with the asserted regularity and
uniqueness. The convergence of $\psi_\xi$ in Theorem~\ref{theorem 2.1} yields
\[
 \|u(t,x_1,y)-U(\xi+\delta(t,y),y)\|_{L^\infty(\Sigma)}
 \longrightarrow0.
\]
By Lemma~\ref{lemma 2.1}, Remark~\ref{remark 2.2} and the
boundedness of $U_\xi$, the triangle inequality gives
\begin{align}\label{2-14}
 \|u(t,x_1,y)-U(\xi+\delta_\infty,y)\|_{L^\infty(\Sigma)}
 \longrightarrow0\qquad(t\to+\infty).
\end{align}
\end{proof}

\section{A Priori Estimates}\label{section 3}
In this section, we prove Proposition \ref{proposition 2.2}. Before starting the proof, we present the following a priori assumption
\begin{align}
	\label{3-1}
	N(T)&:=\sup_{0\le t\le T}\bigl\{\|\psi(t)\|_{H^2}+\|\psi_\xi(t)\|_{H^2}\bigr\}\le\varepsilon,
\end{align}
for some $\varepsilon\ll1$ and $0<T<+\infty$. The constant $C$ may depend on $U$ and $\alpha(y)$, but is independent of $t$ and $T$.

For convenience, we define
\[
R_\delta(t):=e^{-2\lambda_Nt}\|\delta_0\|_{H^2(\omega)}^2.
\]

\begin{lemma}\label{lemma 3.1}
Let $\psi$ be a solution of \eqref{2-6} in $X(0,T)$ for some $T>0$. Under \eqref{3-1}, if $\|\delta_0\|_{H^2(\omega)}$ is sufficiently small, then it holds that
\begin{align}
	\label{3-2}
	&\|\psi(t)\|_{H^2}^2
+\int_0^t\bigl(\|\psi_\xi(s)\|_{H^2}^2
 +\|\psi_y(s)\|_{H^2}^2\bigr)\,ds
\le CI_0^2, \quad 0\le t\le T.
\end{align}

\end{lemma}
\begin{proof}
We first estimate the source term $F$ defined in \eqref{2-7}.
Direct differentiation gives
\begin{align}
	\label{3-3}
	F_y={}&2U_{yy}\delta_y+3U_{\xi y}\delta_y^2
   +U_{\xi\xi}\delta_y^3
 \notag\\
	&+2U_y\delta_{yy}+2U_\xi\delta_y\delta_{yy},
\end{align}
where the derivatives of $U$ are evaluated at $(z,y)$. Moreover, it holds that
\[
\begin{aligned}
F_\xi&=2U_{\xi y}\delta_y+U_{\xi\xi}\delta_y^2,\\
F_{\xi\xi}&=2U_{\xi\xi y}\delta_y+U_{\xi\xi\xi}\delta_y^2,\\
F_{\xi y}&=2U_{\xi yy}\delta_y+3U_{\xi\xi y}\delta_y^2
+U_{\xi\xi\xi}\delta_y^3
+2U_{\xi y}\delta_{yy}+2U_{\xi\xi}\delta_y\delta_{yy}.
\end{aligned}
\]
By \eqref{2-2}, Lemma \ref{lemma 2.1} and Remark \ref{remark 2.2}, it holds that
\begin{align}
	\label{3-4}
	\|F(t)\|_2^2+\|F_\xi(t)\|_2^2+\|F_y(t)\|_2^2+\|F_{\xi\xi}(t)\|_2^2+\|F_{\xi y}(t)\|_2^2\le C R_\delta(t).
\end{align}
The bound \eqref{3-4} shows that all forcing norms used below are controlled by $C R_\delta(t)$, where $C$ is independent of $t$ and $T$.
Applying Taylor's formula to $G$ defined in \eqref{2-7}, we obtain
\begin{align}
	\label{3-5}
	G&=-\psi_\xi^2\int_0^1(1-\tau)f'(S+\tau\psi_\xi)\,d\tau,
\qquad |G|\le C|\psi_\xi|^2.
\end{align}
Multiplying \eqref{2-6} by $\psi$ and integrating by parts over $\Sigma$, we obtain
\begin{align}
	\label{3-6}
	\frac12\frac{d}{dt}\|\psi\|_2^2
+\|\nabla\psi\|_2^2
-\frac12\int_\Sigma f'(S)U_\xi\psi^2\,dx
&=\int_\Sigma (G+F)\psi\,dx.
\end{align}
Since $f'(S)<-a_0<0$ for some $a_0>0$, by \eqref{3-1}, \eqref{3-5} and the Sobolev embedding, we have
\begin{align}
	\label{3-7}
	&\left|\int_\Sigma G\psi\,dx\right|
\le C\|\psi\|_\infty\|\psi_\xi\|_2^2
\le C\varepsilon\|\psi_\xi\|_2^2.
\end{align}
By \eqref{2-3} and Cauchy's inequality, we have
\begin{align}
	\label{3-8}
	\left|2\int_\Sigma U_y\delta_y\psi\,dx\right|
&\le\frac{a_0}{8}\int_\Sigma U_\xi\psi^2\,dx
+C\int_\omega\delta_y^2\int_{\mathbb R}\frac{U_y^2}{U_\xi}\,d\xi\,dy \notag\\
	&\le\frac{a_0}{8}\int_\Sigma U_\xi\psi^2\,dx+C\|\delta_y\|_{L^2(\omega)}^2.
\end{align}
Similarly, we have
\[
\begin{aligned}
\left|\int_\Sigma U_\xi\delta_y^2\psi\,dx\right|
&\le\frac{a_0}{8}\int_\Sigma U_\xi\psi^2\,dx
+C\int_\omega\delta_y^4\,dy\\
&\le\frac{a_0}{8}\int_\Sigma U_\xi\psi^2\,dx
+C\|\delta_y\|_{L^\infty(\omega)}^2\|\delta_y\|_{L^2(\omega)}^2.
\end{aligned}
\]
Combining \eqref{3-6}--\eqref{3-8}, the preceding bound for
$U_\xi\delta_y^2\psi$, and \eqref{2-11}, we first obtain
\begin{align}
	\label{3-9}
	\frac{d}{dt}\|\psi\|_2^2+\mu\|\nabla\psi\|_2^2
+\mu\int_\Sigma U_\xi(z,y)\psi^2\,dx&\le C R_\delta(t).
\end{align}
Integrating \eqref{3-9} over $(0,t)$ gives
\begin{align}
	\label{3-10}
	\|\psi(t)\|_2^2+\int_0^t&\left(\|\nabla\psi(s)\|_2^2
+\int_\Sigma U_\xi\psi(s)^2\,dx\right)ds\le CI_0^2.
\end{align}

Next, we estimate $\|\psi_\xi(t)\|_2^2$ and $\|\psi_y(t)\|_2^2$. Multiplying \eqref{2-6} by $-\psi_{\xi\xi}$ and integrating by parts over $\Sigma$, we obtain
\begin{align}
	\label{3-11}
	&\frac12\frac d{dt}\|\psi_\xi\|_2^2
+\|\psi_{\xi\xi}\|_2^2+\|\psi_{\xi y}\|_2^2
+\frac12\int_\Sigma f'(S)U_\xi\psi_\xi^2\,dx \notag\\
	&=-\int_\Sigma(G+F)\psi_{\xi\xi}\,dx.
\end{align}
By \eqref{3-1}, \eqref{3-5} and Cauchy's inequality, we have
\begin{align}
	\label{3-12}
	\left|\int_\Sigma G\psi_{\xi\xi}\,dx\right|
\le \frac18\|\psi_{\xi\xi}\|_2^2+C\varepsilon^2\|\psi_\xi\|_2^2,
\end{align}
and
\begin{align}
 \label{3-13}
	\left|\int_\Sigma F\psi_{\xi\xi}\,dx\right|
\le \frac18\|\psi_{\xi\xi}\|_2^2+C\|F\|_2^2.
\end{align}
From $|f'(S)U_\xi|\le C$, \eqref{3-4} and \eqref{3-11}-\eqref{3-13}, we obtain
\begin{align}
	\label{3-14}
	\frac d{dt}\|\psi_\xi\|_2^2
+\mu\bigl(\|\psi_{\xi\xi}\|_2^2+\|\psi_{\xi y}\|_2^2\bigr)
&\le C\|\psi_\xi\|_2^2+C R_\delta(t).
\end{align}
Integrating \eqref{3-14} over $(0,t)$ and using \eqref{3-10} yields
\begin{align}
	\label{3-15}
	\|\psi_\xi(t)\|_2^2
+\int_0^t\bigl(\|\psi_{\xi\xi}(s)\|_2^2+\|\psi_{\xi y}(s)\|_2^2\bigr)\,ds
&\le CI_0^2.
\end{align}
Multiplying \eqref{2-6} by $-\psi_{yy}$ and integrating by parts over $\Sigma$, we have
\begin{align}
	\label{3-16}
	\frac12\frac d{dt}\|\psi_y\|_2^2
+\|\psi_{\xi y}\|_2^2+\|\psi_{yy}\|_2^2
	=\int_\Sigma\bigl(b\psi_\xi-G-F\bigr)\psi_{yy}\,dx.
\end{align}
By \eqref{2-8}, \eqref{3-5}, \eqref{3-1} and Cauchy's inequality, we have
\[
\left|\int_\Sigma(b\psi_\xi-G-F)\psi_{yy}\,dx\right|
\le \frac12\|\psi_{yy}\|_2^2
+C\bigl(\|\psi_\xi\|_2^2+\|F\|_2^2\bigr).
\]
It follows from \eqref{3-4} and \eqref{3-16} that
\begin{align}
	\label{3-17}
	\frac d{dt}\|\psi_y\|_2^2
+\mu\bigl(\|\psi_{\xi y}\|_2^2+\|\psi_{yy}\|_2^2\bigr)
&\le C\|\psi_\xi\|_2^2+C R_\delta(t).
\end{align}
Integrating \eqref{3-17} over $(0,t)$ and using \eqref{3-10}, we obtain
\begin{align}
	\label{3-18}
	\|\psi_y(t)\|_2^2
+\int_0^t\bigl(\|\psi_{\xi y}(s)\|_2^2+\|\psi_{yy}(s)\|_2^2\bigr)\,ds
&\le CI_0^2.
\end{align}
To obtain the higher-order estimates, we put $v=\psi_\xi$ and $q=\psi_y$. Differentiating \eqref{2-6} in $\xi$ and $y$, respectively, we obtain
\begin{align}
\label{3-19}
&v_t-\Delta v+bv_\xi+b_\xi v=G_\xi+F_\xi,\\
\label{3-20}
&q_t-\Delta q+bq_\xi+b_yv=G_y+F_y,
\end{align}
where
\begin{align}
	\label{3-21}
	b_\xi&=f'(S)U_\xi,
\qquad b_y=f'(S)\bigl(U_y+U_\xi\delta_y\bigr)+\alpha'(y),
\qquad\|b\|_\infty+\|b_\xi\|_\infty+\|b_y\|_\infty\le C.
\end{align}
To estimate the derivatives of $G$ defined in \eqref{2-7}, Taylor's formula gives
$|f(S+v)-f(S)|\le C|v|$ and
$|f(S+v)-f(S)-f'(S)v|\le C|v|^2$. A direct differentiation yields
\begin{align}
	\label{3-22}
	G_\xi={}&-\bigl[f(S+v)-f(S)-f'(S)v\bigr]U_\xi
-\bigl[f(S+v)-f(S)\bigr]v_\xi, \notag\\
	G_y={}&-\bigl[f(S+v)-f(S)-f'(S)v\bigr]
\bigl(U_y+U_\xi\delta_y\bigr)
-\bigl[f(S+v)-f(S)\bigr]v_y.
\end{align}
Therefore, by \eqref{2-2}, \eqref{3-1}, \eqref{3-22} and Sobolev embedding, we have
\begin{align}
	\label{3-23}
	|G_\xi|&\le C\varepsilon(|v|+|v_\xi|),
\qquad |G_y|\le C\varepsilon(|v|+|v_y|).
\end{align}
By multiplying \eqref{3-19} by $-v_{\xi\xi}$ and integrating over $\Sigma$, we obtain
\begin{align}
	\label{3-24}
	&\frac12\frac d{dt}\|v_\xi\|_2^2
+\|v_{\xi\xi}\|_2^2+\|v_{\xi y}\|_2^2 \notag\\
	&=\int_\Sigma
\bigl(bv_\xi+b_\xi v-G_\xi-F_\xi\bigr)v_{\xi\xi}\,dx.
\end{align}
By Cauchy's inequality, \eqref{3-21} and \eqref{3-23}, we derive that
\begin{align}
	\label{3-25}
	&\left|\int_\Sigma
\bigl(bv_\xi+b_\xi v-G_\xi-F_\xi\bigr)v_{\xi\xi}\,dx\right| \notag\\
	&\le\frac12\|v_{\xi\xi}\|_2^2
+C\bigl(\|v\|_2^2+\|v_\xi\|_2^2+\|F_\xi\|_2^2\bigr).
\end{align}
By \eqref{3-4}, \eqref{3-24} and \eqref{3-25}, we obtain
\begin{align}
	\label{3-26}
	\frac d{dt}\|v_\xi\|_2^2+\mu\bigl(\|v_{\xi\xi}\|_2^2+\|v_{\xi y}\|_2^2\bigr)
&\le C(\|v\|_2^2+\|v_\xi\|_2^2)+C R_\delta(t).
\end{align}
Integrating \eqref{3-26} over $(0,t)$ and using \eqref{3-10} and \eqref{3-15}, we know
\begin{align}
	\label{3-27}
	\|v_\xi(t)\|_2^2
+\int_0^t\bigl(\|v_{\xi\xi}\|_2^2+\|v_{\xi y}\|_2^2\bigr)\,ds&\le CI_0^2.
\end{align}
Next, we estimate the derivatives in $y$. Multiplying \eqref{3-20} by $-q_{yy}=-\psi_{yyy}$ and integrating by parts over $\Sigma$, we conclude
\begin{align}
	\label{3-28}
	\frac12\frac d{dt}\|q_y\|_2^2+\|q_{\xi y}\|_2^2+\|q_{yy}\|_2^2
	=\int_\Sigma
\bigl(bq_\xi+b_yv-G_y-F_y\bigr)q_{yy}\,dx.
\end{align}
Similarly, by \eqref{3-23} and Cauchy's inequality, we have
\begin{align}
	\label{3-29}
	\frac d{dt}\|q_y\|_2^2+\mu(\|q_{\xi y}\|_2^2+\|q_{yy}\|_2^2)
&\le C(\|v\|_2^2+\|v_y\|_2^2)+C R_\delta(t).
\end{align}
Integrating \eqref{3-29} over $(0,t)$ and using \eqref{3-9} and \eqref{3-15}, we obtain
\begin{align}
	\label{3-30}
	&\|q_y(t)\|_2^2+\int_0^t\bigl(\|q_{\xi y}\|_2^2+\|q_{yy}\|_2^2\bigr)\,ds \notag\\
	&\le C\left(\|q_y(0)\|_2^2
+\int_0^t(\|v\|_2^2+\|v_y\|_2^2+\|F_y\|_2^2)\,ds\right)
\le CI_0^2.
\end{align}
Similarly, multiplying \eqref{3-20} by $-q_{\xi\xi}$ and integrating by parts over $\Sigma$, we see
\begin{align}
	\label{3-31}
	\frac d{dt}\|q_\xi\|_2^2+\mu(\|q_{\xi\xi}\|_2^2+\|q_{\xi y}\|_2^2)
&\le C(\|v\|_2^2+\|v_y\|_2^2)+C R_\delta(t).
\end{align}
Consequently, it holds that
\begin{align}
	\label{3-32}
	\|q_\xi(t)\|_2^2+\int_0^t(\|q_{\xi\xi}\|_2^2+\|q_{\xi y}\|_2^2)\,ds&\le CI_0^2.
\end{align}
Combining \eqref{3-10}, \eqref{3-15}, \eqref{3-18} and
\eqref{3-27}--\eqref{3-32}, and noting that $q_\xi=v_y$ and
$\psi_{yy}=q_y$, we obtain \eqref{3-2}.
This completes the proof.
\end{proof}

\begin{lemma}\label{lemma 3.2}
Under the assumptions of Lemma \ref{lemma 3.1}, it holds that
\begin{align}
	\label{3-33}
	\sup_{0\le s\le t}\|\psi_\xi(s)\|_{H^2}^2
+\int_0^t\|\psi_\xi(s)\|_{H^3}^2\,ds&\le CI_0^2,
\qquad 0\le t\le T.
\end{align}
\end{lemma}
\begin{proof}
To obtain the higher-order estimates, we differentiate \eqref{3-19} in $\xi$ and $y$. Putting $r=v_\xi$ and $w=v_y$, we have
\begin{align}
\label{3-34}
&r_t-\Delta r+br_\xi+2b_\xi r+b_{\xi\xi}v
=G_{\xi\xi}+F_{\xi\xi},\\
\label{3-35}
&w_t-\Delta w+bw_\xi+b_y r+b_\xi w+b_{\xi y}v
=G_{\xi y}+F_{\xi y}.
\end{align}
The coefficient derivatives are
\[
\begin{aligned}
b_{\xi\xi}&=f''(S)U_\xi^2+f'(S)U_{\xi\xi},\\
b_{\xi y}&=f''(S)U_\xi(U_y+U_\xi\delta_y)
+f'(S)(U_{\xi y}+U_{\xi\xi}\delta_y).
\end{aligned}
\]
Hence $\|b\|_\infty+\|b_\xi\|_\infty+\|b_y\|_\infty+
\|b_{\xi\xi}\|_\infty+\|b_{\xi y}\|_\infty\le C$.
Multiplying \eqref{3-34} by $-r_{\xi\xi}$ and integrating by parts over $\Sigma$, we obtain
\begin{align}
	\label{3-36}
	&\frac12\frac d{dt}\|r_\xi\|_2^2
+\|r_{\xi\xi}\|_2^2+\|r_{\xi y}\|_2^2 =\int_\Sigma
\bigl(br_\xi+2b_\xi r+b_{\xi\xi}v-G_{\xi\xi}-F_{\xi\xi}\bigr)
 r_{\xi\xi}\,dx.
\end{align}
Similarly, multiplying \eqref{3-34} by $-r_{yy}$ and integrating by parts over $\Sigma$ yields
\begin{align}
	\label{3-37}
	&\frac12\frac d{dt}\|r_y\|_2^2
+\|r_{\xi y}\|_2^2+\|r_{yy}\|_2^2 =\int_\Sigma
\bigl(br_\xi+2b_\xi r+b_{\xi\xi}v-G_{\xi\xi}-F_{\xi\xi}\bigr)
 r_{yy}\,dx.
\end{align}
For $w$, multiplying \eqref{3-35} by $-\Delta w$ and integrating by parts over $\Sigma$, we obtain
\begin{align}
	\label{3-38}
	&\frac12\frac d{dt}\|\nabla w\|_2^2
+\|w_{\xi\xi}\|_2^2+2\|w_{\xi y}\|_2^2+\|w_{yy}\|_2^2 \notag\\
	&=\int_\Sigma
\bigl(bw_\xi+b_y r+b_\xi w+b_{\xi y}v
-G_{\xi y}-F_{\xi y}\bigr)(w_{\xi\xi}+w_{yy})\,dx.
\end{align}
We now estimate the terms on the right-hand sides of \eqref{3-36}--\eqref{3-38} one by one. Since $b$, $b_\xi$, $b_{\xi\xi}$, $b_y$ and $b_{\xi y}$ are uniformly bounded, Cauchy's inequality gives
\begin{align}
	\label{3-39}
	&\left|\int_\Sigma\bigl(br_\xi+2b_\xi r+b_{\xi\xi}v\bigr)r_{\xi\xi}\,dx\right|
+\left|\int_\Sigma\bigl(br_\xi+2b_\xi r+b_{\xi\xi}v\bigr)r_{yy}\,dx\right| \notag\\
	&\le \frac18\bigl(\|r_{\xi\xi}\|_2^2+\|r_{yy}\|_2^2\bigr)
+C\bigl(\|v\|_2^2+\|\nabla v\|_2^2+\|D^2v\|_2^2\bigr),
\end{align}
and
\begin{align}
	\label{3-40}
	&\left|\int_\Sigma\bigl(bw_\xi+b_y r+b_\xi w+b_{\xi y}v\bigr)
(w_{\xi\xi}+w_{yy})\,dx\right| \notag\\
	&\le\frac18\bigl(\|w_{\xi\xi}\|_2^2+\|w_{yy}\|_2^2\bigr)+C\|v\|_{H^2}^2.
\end{align}
From \eqref{3-4} and Cauchy's inequality, we obtain
\begin{align}
	\label{3-41}
	&\left|\int_\Sigma
\bigl[F_{\xi\xi}(r_{\xi\xi}+r_{yy})+F_{\xi y}(w_{\xi\xi}+w_{yy})\bigr]\,dx\right| \notag\\
	&\le\frac18\bigl(\|r_{\xi\xi}\|_2^2+\|r_{yy}\|_2^2+\|w_{\xi\xi}\|_2^2+\|w_{yy}\|_2^2\bigr)
+CR_\delta(t).
\end{align}
It remains to estimate the nonlinear terms $G_{\xi\xi}$ and $G_{\xi y}$.
Differentiating the expression for $G$ in \eqref{2-7} twice, we obtain
\begin{align}
	\label{3-42}
	-G_{\xi\xi}={}&\bigl(f(S+v)-f(S)-f'(S)v\bigr)S_{\xi\xi}\notag\\
	&+\bigl(f(S+v)-f(S)\bigr)v_{\xi\xi}
+f'(S+v)v_\xi^2 \notag\\
	&+2\bigl(f'(S+v)-f'(S)\bigr)S_\xi v_\xi \notag\\
	&+\bigl(f'(S+v)-f'(S)-f''(S)v\bigr)S_\xi^2.
\end{align}
\begin{align}
	\label{3-43}
	-G_{\xi y}={}&\bigl(f(S+v)-f(S)-f'(S)v\bigr)S_{\xi y}\notag\\
	&+\bigl(f(S+v)-f(S)\bigr)v_{\xi y}
+f'(S+v)v_\xi v_y \notag\\
	&+\bigl(f'(S+v)-f'(S)\bigr)
\bigl(S_\xi v_y+S_yv_\xi\bigr) \notag\\
	&+\bigl(f'(S+v)-f'(S)-f''(S)v\bigr)S_\xi S_y.
\end{align}
Applying Taylor's formula in \eqref{3-42}--\eqref{3-43}, we obtain
\begin{align}
	\label{3-44}
	|G_{\xi\xi}|+|G_{\xi y}|
&\le C\bigl(|v|^2+|v||\nabla v|+|v||D^2v|+|\nabla v|^2\bigr).
\end{align}
Using \eqref{3-1}, \eqref{3-42}--\eqref{3-43} and
$H^2(\Sigma)\hookrightarrow L^\infty(\Sigma)$, we have
\begin{align}
	\label{3-45}
	&\big\|\,|v|^2+|v||\nabla v|+|v||D^2v|\,\big\|_2^2 \notag\\
	&\le C\varepsilon^2\bigl(\|v\|_2^2+
\|\nabla v\|_2^2+\|D^2v\|_2^2\bigr).
\end{align}
For the remaining term $|\nabla v|^2$, the spatial
Gagliardo--Nirenberg inequality yields
\begin{align}
	\label{3-46}
	\|\nabla v\|_{L^4}^4
&\le C\|\nabla v\|_2^2\bigl(\|\nabla v\|_2^2+\|D^2v\|_2^2\bigr).
\end{align}
By \eqref{3-1}, Lemma \ref{lemma 3.1} and \eqref{3-46}, we obtain
\begin{align}
	\label{3-47}
	\int_0^t\int_\Sigma|\nabla v|^4\,dxds
&\le C\sup_{0\le s\le t}\|\nabla v(s)\|_2^2
\int_0^t\|v(s)\|_{H^2}^2\,ds \notag\\
	&\le C\varepsilon^2 I_0^2.
\end{align}
Moreover, \eqref{3-44}--\eqref{3-45} give
\begin{align}
	\label{3-48}
	\|G_{\xi\xi}\|_2^2+\|G_{\xi y}\|_2^2
&\le C\varepsilon^2\|v\|_{H^2}^2+C\|\nabla v\|_{L^4}^4.
\end{align}
By \eqref{3-48} and Cauchy's inequality, we have
\begin{align*}
&\left|\int_\Sigma
\bigl[G_{\xi\xi}(r_{\xi\xi}+r_{yy})+G_{\xi y}(w_{\xi\xi}+w_{yy})\bigr]\,dx\right|\notag\\
&\le \frac18\bigl(\|r_{\xi\xi}\|_2^2+\|r_{yy}\|_2^2+
\|w_{\xi\xi}\|_2^2+\|w_{yy}\|_2^2\bigr)\notag\\
&\ \ \ +C\varepsilon^2\|v\|_{H^2}^2+C\|\nabla v\|_{L^4}^4,
\end{align*}
which together with \eqref{3-36}--\eqref{3-38} and \eqref{3-39}--\eqref{3-41} yields
\begin{align}
	\label{3-49}
	&\frac d{dt}\bigl(\|\nabla r\|_2^2+\|\nabla w\|_2^2\bigr)
+\mu\bigl(\|D^2r\|_2^2+\|D^2w\|_2^2\bigr) \notag\\
	&\le C\|v\|_{H^2}^2+C\|\nabla v\|_4^4+C R_\delta(t).
\end{align}
Integrating \eqref{3-49}, applying \eqref{3-47} and
Lemma \ref{lemma 3.1}, we derive
\begin{align}
	\label{3-50}
	&\sup_{0\le s\le t}\bigl(\|\nabla r(s)\|_2^2+\|\nabla w(s)\|_2^2\bigr) \notag\\
	&\ \ \ +\int_0^t\bigl(\|r_{\xi\xi}(s)\|_2^2+\|r_{yy}(s)\|_2^2+\|w_{\xi\xi}(s)\|_2^2+\|w_{yy}(s)\|_2^2\bigr)\,ds
\le CI_0^2.
\end{align}
Since $r=v_\xi$ and $w=v_y$, the terms $\|\nabla r\|_2^2+\|\nabla w\|_2^2$ control all second-order derivatives of $v$, while $\|D^2r\|_2^2+\|D^2w\|_2^2$ control all third-order derivatives. Hence, by \eqref{3-2} and \eqref{3-50}, we have
\[
\sup_{0\le s\le t}\|v(s)\|_{H^2}^2
+\int_0^t\|v(s)\|_{H^3}^2\,ds\le CI_0^2.
\]
This proves \eqref{3-33}.
\end{proof}

Lemmas \ref{lemma 3.1} and \ref{lemma 3.2} yield Proposition~\ref{proposition 2.2}.

\section{Convergence Rate}\label{section 4}
In this section, we derive the convergence rate of $u(t,x)$ to $U(\xi+\delta(t,y),y)$ by means of time-weighted energy estimates. Fix $\gamma>0$. We first introduce the spatial weight used in these estimates.

To control the nonconstant transverse drift in the weighted estimate, we introduce a fixed correction. Let $\chi(y)$ be the solution of
\begin{equation}\label{4-1}
\begin{cases}
\chi_{yy}=\bar\alpha-\alpha(y),\quad\text{in }\omega,\\
\chi_y=0,\quad\text{on }\partial\omega,\\
\displaystyle\int_\omega\chi(y)\,dy=0.
\end{cases}
\end{equation}
Integrating the differential equation in \eqref{4-1} once, we obtain
\[
\chi_y(y)=\int_{d_1}^{y}
\bigl(\bar\alpha-\alpha(\zeta)\bigr)\,d\zeta+C_1.
\]
The boundary condition $\chi_y(d_1)=0$ gives $C_1=0$.
Moreover, the compatibility condition
\[
\int_\omega\bigl(\bar\alpha-\alpha(y)\bigr)\,dy=0
\]
ensures that $\chi_y(\bar d_1)=0$.

Integrating once more yields
\[
\chi(y)=\int_{d_1}^{y}\chi_y(\zeta)\,d\zeta+C_2.
\]
The zero-mean condition uniquely determines
\[
C_2=-\frac1{|\omega|}
\int_\omega\int_{d_1}^{s}\chi_y(\zeta)\,d\zeta\,ds.
\]
Thus \eqref{4-1} has a unique solution.
Choose $L>1$ sufficiently large and first define the base weight
\[
\rho=\xi+\chi(y),\qquad W(\xi,y):=(L^2+\rho^2)^{1/2}.
\]
For $-1\le\beta\le\gamma$, we then set
\begin{equation}\label{4-2}
W_\beta(\xi,y):=W(\xi,y)^\beta.
\end{equation}
Thus $|v|_{\beta,W}^2=\int_\Sigma W_\beta(\xi,y)|v(x)|^2\,dx$.
Since $\chi_y=0$ on $\partial\omega$, $(W_\beta)_y=0$ at the lateral boundary.

We now state the convergence-rate theorem.
\begin{theorem}\label{theorem 4.1}
Assume \eqref{1-4} holds. Suppose $\delta_0\in H^2(\omega)$, $\psi_0,\psi_{0\xi}\in H^2(\Sigma)$ and $|\psi_0|_{\gamma,W}<+\infty$, with $\delta_{0y}=(\psi_0)_y=(\psi_{0\xi})_y=0$ on $\partial\omega$. Then there exists $\bar\varepsilon>0$ such that, if $I_0\le\bar\varepsilon$, the problem \eqref{2-6} has a unique global solution $\psi\in X(0,+\infty)$ satisfying
\begin{align}
	\label{4-3}
	&(1+t)^{\gamma+\eta}\bigl(\|\psi(t)\|_{H^2}^2+\|\psi_\xi(t)\|_{H^2}^2\bigr)
+\int_0^t(1+s)^{\gamma+\eta}\|\psi_\xi(s)\|_{H^3}^2\,ds \notag\\
	&\le C_{\gamma,\eta}(1+t)^\eta
\bigl(\|\psi_0\|_{H^2}^2+\|\psi_{0\xi}\|_{H^2}^2+\|\delta_0\|_{H^2(\omega)}^2+|\psi_0|_{\gamma,W}^2\bigr),
\end{align}
where $\eta=0$ if $\gamma$ is an integer, while $\eta>0$ may be arbitrarily fixed if $\gamma$ is not an integer.
\end{theorem}
\begin{proof}[Proof of Theorem~\ref{theorem 1.2}]
Since $\chi$ is bounded, the definition of $W$ gives
$c\langle\xi\rangle\le W(\xi,y)\le C\langle\xi\rangle$
for some constants $c,C>0$. Hence the initial weighted condition in
Theorem~\ref{theorem 1.2} implies $|\psi_0|_{\gamma,W}<\infty$.
Theorem~\ref{theorem 4.1} and Sobolev embedding yield
\[
 \begin{aligned}
 \|u(t,x_1,y)-U(\xi+\delta(t,y),y)\|_{L^\infty(\Sigma)}
 &\le C\|\psi_\xi(t)\|_{H^2(\Sigma)}\\
 &\le C_\gamma(1+t)^{-\gamma/2}.
 \end{aligned}
\]
Since $\delta(t)-\delta_\infty$ decays exponentially by
Lemma~\ref{lemma 2.1} and Remark~\ref{remark 2.2}, and $U_\xi$ is
bounded, the triangle inequality gives
\begin{align}\label{4-4}
 \|u(t,x_1,y)-U(\xi+\delta_\infty,y)\|_{L^\infty(\Sigma)}
 \le C_\gamma(1+t)^{-\gamma/2}.
\end{align}
\end{proof}

\begin{lemma}\label{lemma 4.1}
For every fixed $\gamma>0$, there exist $L>1$ and $\mu_0,\mu_1>0$, independent of $\beta\in[0,\gamma]$, $t$, $\xi$ and $y$, such that
\begin{align}
	\label{4-5}
	Q_\beta(t,\xi,y):={}&-f'(S)U_\xi(z,y)W_\beta
-\bigl(f(S)+\bar\alpha+c_*\bigr)\partial_\rho W_\beta \notag\\
	&-\bigl(1+\chi_y^2\bigr)\partial_{\rho\rho}W_\beta \notag\\
	&\ge \mu_0U_\xi(z,y)W_\beta+\mu_1\beta W_{\beta-1},
\end{align}
where the constants $\mu_0$ and $\mu_1$ may depend on $\gamma$, $\alpha(y)$, the front $U$ and $\|\delta_0\|_{H^2(\omega)}$.
\end{lemma}
\begin{proof}
Since $f$ is strictly decreasing and $U$ tends uniformly to $0$ and $1$ at the two ends, the speed relation \eqref{1-7} shows that
\[
f(0)+\bar\alpha+c_*>0>f(1)+\bar\alpha+c_*.
\]
By the boundedness of $\chi$ and the bound for $\delta$ in \eqref{2-10} and Remark~\ref{remark 2.2}, there exist constants $R,m_0>0$, which may depend on $\|\delta_0\|_{H^2(\omega)}$, such that, whenever $|\rho|\ge R$,
\[
-\bigl(f(S)+\bar\alpha+c_*\bigr)\rho\ge m_0|\rho|.
\]
Moreover, we have
\[
\partial_\rho W_\beta
=\frac{\beta\rho}{L^2+\rho^2}W_\beta,
\qquad
\partial_{\rho\rho}W_\beta
=\frac{\beta\bigl[L^2+(\beta-1)\rho^2\bigr]}{(L^2+\rho^2)^2}W_\beta.
\]
Increase $R$ if necessary, depending also on $\gamma$ and $\|\chi_y\|_\infty$, so that the positive drift contribution absorbs the term containing $\partial_{\rho\rho}W_\beta$. Then
\[
Q_\beta\ge a_0U_\xi W_\beta+\mu_\gamma\beta W_{\beta-1},
\qquad |\rho|\ge R,
\]
where $a_0=\min_{[0,1]}(-f')>0$.
On $|\rho|\le R$, the strict positivity of $U_\xi$ and the uniform boundedness of $\delta$ imply $U_\xi\ge m_R>0$. Since
\[
\frac{|\partial_\rho W_\beta|+|\partial_{\rho\rho}W_\beta|}{W_\beta}
\le\frac{C_{\gamma,R}}{L^2},
\qquad (|\rho|\le R),
\]
we choose $L$ sufficiently large so that these contributions are absorbed by $a_0U_\xi W_\beta$, still leaving a positive multiple of $\beta W_{\beta-1}$. Combining the two regions proves \eqref{4-5}.
\end{proof}

Assume that $\psi$ is a solution of \eqref{2-6} in $X(0,T)$,
that \eqref{3-1} holds, and that $\|\delta_0\|_{H^2(\omega)}$
is sufficiently small as required in Lemma~\ref{lemma 3.1}.
By direct calculation, we have
\[
\begin{aligned}
(W_\beta)_\xi&=\partial_\rho W_\beta,\\
(W_\beta)_y&=\chi_y\partial_\rho W_\beta,\\
\Delta W_\beta&=(1+\chi_y^2)\partial_{\rho\rho}W_\beta
+(\bar\alpha-\alpha(y))\partial_\rho W_\beta.
\end{aligned}
\]
For $0\le\beta\le\gamma$, we multiply \eqref{2-6} by
$W_\beta\psi$ and integrate over $\Sigma$.
Since $W_\beta$ is independent of $t$, we have
\[
\int_\Sigma W_\beta\psi_t\psi\,dx
=\frac12\frac{d}{dt}|\psi(t)|_{\beta,W}^2.
\]
Integration by parts gives
\[
\begin{aligned}
	-\int_\Sigma W_\beta\psi\Delta\psi\,dx
	&=\int_\Sigma W_\beta|\nabla\psi|^2\,dx
	-\frac12\int_\Sigma(\Delta W_\beta)\psi^2\,dx,\\
	\int_\Sigma W_\beta b\psi_\xi\psi\,dx
	&=-\frac12\int_\Sigma
	\bigl(b_\xi W_\beta+b\partial_\rho W_\beta\bigr)\psi^2\,dx.
\end{aligned}
\]
Since $b_\xi=f'(S)U_\xi$ and
$b+\bar\alpha-\alpha(y)=f(S)+\bar\alpha+c_*$,
the definition of $Q_\beta$ in \eqref{4-5} yields
\begin{align}
	\label{4-6}
	&\frac12\frac{d}{dt}|\psi(t)|_{\beta,W}^2
	+\int_\Sigma W_\beta|\nabla\psi|^2\,dx
	+\frac12\int_\Sigma Q_\beta\psi^2\,dx \notag\\
	&=\int_\Sigma W_\beta(G+F)\psi\,dx.
\end{align}
By \eqref{3-5}, the a priori assumption \eqref{3-1},
and Sobolev embedding, we have
\[
|G|\le C|\psi_\xi|^2,
\qquad \|\psi(t)\|_{L^\infty(\Sigma)}+\|\psi_\xi(t)\|_{L^\infty(\Sigma)}\le C\varepsilon.
\]
Hence, for any $\theta\ge0$, we obtain
\begin{align}
	\label{4-7}
	&\left|\int_0^t(1+s)^\theta\int_\Sigma W_\beta G\psi\,dxds\right|
\le C\varepsilon\int_0^t(1+s)^\theta
\int_\Sigma W_\beta|\psi_\xi|^2\,dxds.
\end{align}
The endpoint expansions in \cite[Theorems~3.1--3.2]{CaiLiuMeiPartI},
used above to obtain \eqref{2-3}, also yield the weighted estimate below.
Indeed, $|U_y|^2/U_\xi$ decays exponentially at both ends.
Since $\chi$ is bounded and $\delta$ is uniformly bounded by
Lemma~\ref{lemma 2.1}, polynomial weighting and shifts in the
bounded range below preserve integrability uniformly:
\begin{align}
	\label{4-8}
	&\sup_{\substack{y\in\bar\omega\\|\zeta|\le\sup_t\|\delta(t)\|_\infty}}
\int_{\mathbb R}W_\gamma(\xi,y)
\frac{|U_y(\xi+\zeta,y)|^2}{U_\xi(\xi+\zeta,y)}\,d\xi
<+\infty.
\end{align}
From the definition of $F$ in \eqref{2-7}, we have
\[
\int_\Sigma W_\beta F\psi\,dx
=2\int_\Sigma W_\beta U_y\delta_y\psi\,dx
+\int_\Sigma W_\beta U_\xi\delta_y^2\psi\,dx.
\]
By Cauchy's inequality, \eqref{4-8} and $0\le\beta\le\gamma$, we obtain
\begin{align}
	\label{4-9}
	&\left|2\int_\Sigma W_\beta U_y\delta_y\psi\,dx\right| \notag\\
	&\le\frac{\mu_0}{16}\int_\Sigma W_\beta U_\xi\psi^2\,dx
+C\int_\omega\delta_y^2\left(\int_\mathbb R W_\beta\frac{|U_y|^2}{U_\xi}\,d\xi\right)dy \notag\\
	&\le\frac{\mu_0}{16}\int_\Sigma W_\beta U_\xi\psi^2\,dx
+C_\gamma\|\delta_y\|_{L^2(\omega)}^2.
\end{align}
The second term is treated in the same way. From \eqref{2-1}, we obtain
\begin{align}
	\label{4-10}
	\left|\int_\Sigma W_\beta U_\xi\delta_y^2\psi\,dx\right| \le\frac{\mu_0}{16}\int_\Sigma W_\beta U_\xi\psi^2\,dx
+C_\gamma\int_\omega|\delta_y|^4\,dy.
\end{align}
Consequently, by Lemma \ref{lemma 2.1} and Remark \ref{remark 2.2}, we obtain
\begin{align}
	\label{4-11}
	\left|\int_\Sigma W_\beta F\psi\,dx\right|
&\le\frac{\mu_0}{8}\int_\Sigma W_\beta U_\xi\psi^2\,dx
+C_\gamma\bigl(\|\delta_y\|_{L^2(\omega)}^2
+\|\delta_y\|_{L^\infty(\omega)}^2\|\delta_y\|_{L^2(\omega)}^2\bigr) \notag\\
	&\le\frac{\mu_0}{8}\int_\Sigma W_\beta U_\xi\psi^2\,dx
+C_\gamma R_\delta(t).
\end{align}
Integrating \eqref{4-6} with  $(1+s)^\theta$, using Lemma \ref{lemma 4.1}, and taking $\varepsilon>0$ sufficiently small in \eqref{4-7}, we infer that
\[
\begin{aligned}
&(1+t)^\theta|\psi(t)|_{\beta,W}^2
+\mu\int_0^t(1+s)^\theta\int_\Sigma W_\beta|\nabla\psi|^2\,dxds\\
&\quad+\mu\int_0^t(1+s)^\theta\int_\Sigma W_\beta U_\xi\psi^2\,dxds
+\mu\beta\int_0^t(1+s)^\theta|\psi(s)|_{\beta-1,W}^2\,ds\\
&\le C\Bigl[|\psi_0|_{\beta,W}^2
+\theta\int_0^t(1+s)^{\theta-1}|\psi(s)|_{\beta,W}^2\,ds
+\int_0^t(1+s)^\theta e^{-2\lambda_Ns}\|\delta_0\|_{H^2(\omega)}^2\,ds\Bigr].
\end{aligned}
\]
Since $\int_0^{+\infty}(1+s)^\theta e^{-2\lambda_Ns}\,ds<+\infty$ for every fixed $\theta$, we obtain
\begin{align}
	\label{4-12}
	&(1+t)^\theta|\psi(t)|_{\beta,W}^2
+\mu\int_0^t(1+s)^\theta\int_\Sigma W_\beta|\nabla\psi|^2\,dx\,ds
+\mu\beta\int_0^t(1+s)^\theta|\psi(s)|_{\beta-1,W}^2\,ds \notag\\
	&\le C_{\gamma,\theta}\left[|\psi_0|_{\beta,W}^2
+\theta\int_0^t(1+s)^{\theta-1}|\psi(s)|_{\beta,W}^2\,ds
+\|\delta_0\|_{H^2(\omega)}^2\right].
\end{align}

The inequality \eqref{4-12} leads to the following estimates.
\begin{lemma}\label{lemma 4.2}
Let $\gamma>0$, $m:=\lfloor\gamma\rfloor$, and let $\psi\in X(0,T)$ be a solution of \eqref{2-6} for some $T>0$. Suppose that \eqref{3-1} holds, $\|\delta_0\|_{H^2(\omega)}$ is sufficiently small, $\delta_{0y}=0$ on $\partial\omega$, and $|\psi_0|_{\gamma,W}<+\infty$.
 Then, for every integer $k=0,1,\cdots,m$ and $0\le t\le T$, it holds that
\begin{align}
	\label{4-13}
	&(1+t)^k|\psi(t)|_{\gamma-k,W}^2
+(\gamma-k)\int_0^t(1+s)^k|\psi(s)|_{\gamma-k-1,W}^2\,ds \notag\\
	&\quad+\int_0^t(1+s)^k\int_\Sigma W_{\gamma-k}|\nabla\psi(s)|^2\,dx\,ds
\le C_\gamma\bigl(|\psi_0|_{\gamma,W}^2+\|\delta_0\|_{H^2(\omega)}^2\bigr).
\end{align}
\end{lemma}
\begin{proof}
For $k=0$, take $(\theta,\beta)=(0,\gamma)$ in \eqref{4-12}.
Suppose that \eqref{4-13} holds at level $k-1$, where $1\le k\le m$.
Taking $(\theta,\beta)=(k,\gamma-k)$ in \eqref{4-12},
the time-weighted term on the right-hand side is controlled by the
second term in \eqref{4-13} at level $k-1$. Hence \eqref{4-13}
holds at level $k$, completing the induction.
\end{proof}
When $\gamma$ is an integer, Lemma~\ref{lemma 4.2} with $k=\gamma$ gives the required lower-order time decay. For noninteger $\gamma$, we have the following lemma.
\begin{lemma}\label{lemma 4.3}
Let $\gamma>0$ be noninteger and $\eta>0$. Under the assumptions of Lemma \ref{lemma 4.2}, for $0\le t\le T$, it holds that
\begin{align}
	\label{4-14}
	(1+t)^{\gamma+\eta}\|\psi(t)\|_2^2
+\int_0^t(1+s)^{\gamma+\eta}\|\nabla\psi(s)\|_2^2\,ds
&\le C_{\gamma,\eta}(1+t)^\eta
\bigl(|\psi_0|_{\gamma,W}^2+\|\delta_0\|_{H^2(\omega)}^2\bigr).
\end{align}
\end{lemma}
\begin{proof}
Write $\gamma=m+r$, $0<r<1$. By Lemma \ref{lemma 4.2} with $k=m$, we have

\begin{align}
	\label{4-15}
	(1+t)^m|\psi(t)|_{r,W}^2
+r\int_0^t(1+s)^m|\psi(s)|_{r-1,W}^2\,ds\le C_\gamma I_\gamma^2,
\end{align}

where $I_\gamma^2:=|\psi_0|_{\gamma,W}^2+\|\delta_0\|_{H^2(\omega)}^2$. For each fixed $s$, the weighted H\"older inequality gives

\begin{align}
	\label{4-16}
	\|\psi(s)\|_2^2\le |\psi(s)|_{r,W}^{2(1-r)}|\psi(s)|_{r-1,W}^{2r}.
\end{align}

Hence, from \eqref{4-15} and \eqref{4-16}, we obtain
\begin{align}
	\label{4-17}
	&\int_0^t(1+s)^{\gamma+\eta-1}\|\psi(s)\|_2^2\,ds\le\int_0^t(1+s)^{m(1-r)}|\psi(s)|_{r,W}^{2(1-r)}(1+s)^{mr+r+\eta-1}|\psi(s)|_{r-1,W}^{2r}\,ds \notag\\
	&\le C_\gamma (I_\gamma^2)^{1-r}
\int_0^t(1+s)^{r+\eta-1}
\left((1+s)^m|\psi(s)|_{r-1,W}^2\right)^r\,ds.
\end{align}
By H\"older's inequality in time and \eqref{4-15}, we have

\begin{align*}
&\int_0^t(1+s)^{r+\eta-1}
\left((1+s)^m|\psi(s)|_{r-1,W}^2\right)^r ds\\
&\le\left(\int_0^t(1+s)^m|\psi(s)|_{r-1,W}^2 ds\right)^r
\left(\int_0^t(1+s)^{-1+\eta/(1-r)}ds\right)^{1-r}\\
&\le C_{\gamma,\eta}(1+t)^\eta(I_\gamma^2)^r.
\end{align*}
Therefore, we get
\begin{align}
	\label{4-18}
	\int_0^t(1+s)^{\gamma+\eta-1}\|\psi(s)\|_2^2\,ds
&\le C_{\gamma,\eta}(1+t)^\eta I_\gamma^2.
\end{align}
Finally, taking $(\theta,\beta)=(\gamma+\eta,0)$ in \eqref{4-12} and using \eqref{4-18}, we obtain \eqref{4-14}.
\end{proof}

\begin{lemma}\label{lemma 4.4}
Let $\gamma>0$, $\delta_0\in H^2(\omega)$ and
$\psi_0,\psi_{0\xi}\in H^2(\Sigma)$ with $|\psi_0|_{\gamma,W}<+\infty$,
and let $\psi\in X(0,T)$ solve \eqref{2-6}.
Suppose that \eqref{3-1} holds, $\|\delta_0\|_{H^2(\omega)}$ is
sufficiently small, and $\delta_{0y}=0$ on $\partial\omega$. Let $\eta=0$ if $\gamma$ is an integer, and let $\eta>0$
be arbitrary if $\gamma$ is not an integer. Then, for $0\le t\le T$, it holds that
\begin{align}
\label{4-19}
&(1+t)^{\gamma+\eta}
\bigl(\|\psi(t)\|_{H^2}^2+\|\psi_\xi(t)\|_{H^2}^2\bigr)\notag\\
&\ \ \ +\int_0^t(1+s)^{\gamma+\eta}
\|\psi_\xi(s)\|_{H^3}^2\,ds\notag\\
&\le C_{\gamma,\eta}(1+t)^\eta
\bigl(I_0^2+|\psi_0|_{\gamma,W}^2\bigr).
\end{align}
\end{lemma}
\begin{proof}
Let $\theta=\gamma+\eta$ and set
\[
J_\theta(t):=\int_0^t(1+s)^\theta\|\nabla\psi(s)\|_2^2\,ds.
\]
Multiplying \eqref{3-14} and \eqref{3-17} by $(1+t)^\theta$
and integrating over $(0,t)$, we obtain
\begin{align}
    \label{4-20}
    &(1+t)^\theta\bigl(\|\psi_\xi(t)\|_2^2+\|\psi_y(t)\|_2^2\bigr)\notag\\
    &\ \ \ +\mu\int_0^t(1+s)^\theta
    \bigl(\|\nabla\psi_\xi(s)\|_2^2+\|\nabla\psi_y(s)\|_2^2\bigr)\,ds\notag\\
    &\le C_\theta\bigl(I_0^2+J_\theta(t)\bigr).
\end{align}
Next, multiplying \eqref{3-26}, \eqref{3-29} and \eqref{3-31}
by $(1+t)^\theta$, integrating over $(0,t)$ and using
\eqref{4-20}, we have
\begin{align}
    \label{4-21}
    &(1+t)^\theta\bigl(\|\psi_{\xi\xi}(t)\|_2^2
    +\|\psi_{yy}(t)\|_2^2+\|\psi_{\xi y}(t)\|_2^2\bigr)\notag\\
    &\ \ \ +\mu\int_0^t(1+s)^\theta
    \bigl(\|\nabla\psi_{\xi\xi}(s)\|_2^2
    +\|\nabla\psi_{yy}(s)\|_2^2
    +\|\nabla\psi_{\xi y}(s)\|_2^2\bigr)\,ds\notag\\
    &\le C_\theta\bigl(I_0^2+J_\theta(t)\bigr).
\end{align}
Finally, multiplying \eqref{3-49} by $(1+t)^\theta$
and using \eqref{4-21}, we obtain
\begin{align}
    \label{4-22}
    &(1+t)^\theta\bigl(\|\nabla\psi_{\xi\xi}(t)\|_2^2
    +\|\nabla\psi_{\xi y}(t)\|_2^2\bigr)\notag\\
    &\ \  \ +\mu\int_0^t(1+s)^\theta
    \bigl(\|D^2\psi_{\xi\xi}(s)\|_2^2
    +\|D^2\psi_{\xi y}(s)\|_2^2\bigr)\,ds\notag\\
    &\le C_\theta\left[I_0^2+J_\theta(t)
    +\int_0^t(1+s)^\theta
    \|\nabla\psi_\xi(s)\|_{L^4}^4\,ds\right].
\end{align}
Combining \eqref{4-20}--\eqref{4-22} yields
\begin{align}
    \label{4-23}
    &(1+t)^\theta\bigl(\|\nabla\psi(t)\|_{H^1}^2
    +\|\psi_\xi(t)\|_{H^2}^2\bigr)
    +\mu\int_0^t(1+s)^\theta\|\psi_\xi(s)\|_{H^3}^2\,ds\notag\\
    &\le C_\theta\left[I_0^2+J_\theta(t)
    +\int_0^t(1+s)^\theta
    \|\nabla\psi_\xi(s)\|_{L^4}^4\,ds\right].
\end{align}
As in the proof of \eqref{3-47}, the Gagliardo--Nirenberg
inequality \eqref{3-46} and the a priori assumption \eqref{3-1}
give
\begin{align}
    \label{4-24}
    &\int_0^t(1+s)^\theta
    \|\nabla\psi_\xi(s)\|_{L^4}^4\,ds\notag\\
    &\le C\sup_{0\le s\le t}\|\nabla\psi_\xi(s)\|_2^2
    \int_0^t(1+s)^\theta\|\psi_\xi(s)\|_{H^2}^2\,ds\notag\\
    &\le C\varepsilon^2
    \int_0^t(1+s)^\theta\|\psi_\xi(s)\|_{H^2}^2\,ds.
\end{align}
Taking $\varepsilon>0$ sufficiently small and using \eqref{4-22} and \eqref{4-23},
we obtain
\begin{align}
    \label{4-25}
    &(1+t)^\theta\bigl(\|\nabla\psi(t)\|_{H^1}^2
    +\|\psi_\xi(t)\|_{H^2}^2\bigr)
    +\int_0^t(1+s)^\theta\|\psi_\xi(s)\|_{H^3}^2\,ds\notag\\
    &\le C_\theta\bigl(I_0^2+J_\theta(t)\bigr).
\end{align}
If $\gamma$ is an integer, Lemma~\ref{lemma 4.2} with
$k=\gamma$ applies; otherwise, we use Lemma~\ref{lemma 4.3}.
In both cases, we have
\begin{align}
    \label{4-26}
    &(1+t)^\theta\|\psi(t)\|_2^2+J_\theta(t)\le C_{\gamma,\eta}(1+t)^\eta
    \bigl(|\psi_0|_{\gamma,W}^2+\|\delta_0\|_{H^2(\omega)}^2\bigr).
\end{align}
Combining \eqref{4-25} and \eqref{4-26}, we obtain \eqref{4-19}.
\end{proof}

Theorem~\ref{theorem 4.1} follows from
Lemmas~\ref{lemma 4.2}--\ref{lemma 4.4} and Theorem~\ref{theorem 2.1}. Theorem~\ref{theorem 1.2} follows from the convergence estimate \eqref{4-4}.

{\bf Acknowledgments}. The work was done when the author Y. Cai visited McGill University as a Ph.D. trainee supported by the China Scholarship Council (CSC No. 202506170047).  He would like to thank McGill University for its hospitality and the CSC for financial support.  The research of C. Liu was partially supported by the Science and Technology Development Plan Project of Jilin Province, China (No. 20250102009JC). The
research of M. Mei was partially supported by NSERC grant RGPIN 2022-03374 and the National Natural Science Foundation of China (No. W2431005).

{\bf Declaration}. This is an original study, no AI is applied for mathematical ideas and proofs.

\end{document}